\documentclass[11pt]{article}

\usepackage[
    a4paper,
    inner=1.05in,
    outer=1.05in,
    top=0.8in,
    bottom=1in,
    marginparwidth=1.05in,
    marginparsep=0.18in
]{geometry}

\usepackage[T1]{fontenc}
\usepackage[utf8]{inputenc}

\usepackage{libertinus}

\usepackage{microtype}
\usepackage{setspace}
\usepackage{amsmath, amssymb, amsthm}
\usepackage{mathtools}
\numberwithin{equation}{section}

\usepackage{centernot}
\usepackage{xcolor}

\usepackage[
    colorlinks=true,
    linkcolor=blue!60!black,
    citecolor=blue!60!black,
    urlcolor=blue!60!black
]{hyperref}

\theoremstyle{plain}
\newtheorem{theorem}{Theorem}[section]
\newtheorem{proposition}[theorem]{Proposition}
\newtheorem{lemma}[theorem]{Lemma}
\newtheorem{corollary}[theorem]{Corollary}

\theoremstyle{definition}

\theoremstyle{remark}
\newtheorem{remark}[theorem]{Remark}

\newcounter{ConstC}
\newcounter{Constc}

\newcommand{\eps}{\varepsilon}

\title{\textbf{Slightly supercritical one-arm for Bernoulli percolation in high dimensions}}
\author{
Carlos Mart\'inez-Arevalo\thanks{Institute for Applied Mathematics, University of Bonn, Endenicher Allee 60, 53115 Bonn, Germany.  
Email: \texttt{cmartine@uni-bonn.de}}
}
\date{\today}

\begin{document}

\maketitle

\begin{abstract}
We study slightly supercritical Bernoulli bond percolation on $\mathbb Z^d$ with $d\ge12$. We prove that the probability that the origin belongs to a finite cluster of radius at least $R$ satisfies

\[
\mathbf P_p\big(R\le \mathrm{rad}( \mathcal C(0))<\infty\big) \asymp R^{-2} e^{-\Theta(R\sqrt{p-p_c})},
\]
uniformly as $p\downarrow p_c$. As a consequence we obtain that the supercritical correlation length is $\asymp \frac{1}{\sqrt{p-p_c}}$, which matches the already known subcritical counterpart. 

Our main tools are a link between disconnection and potential theory, via a notion of capacity introduced by Asselah, Schapira and Sousi \cite{asselah2025capacity}, and a lower tail estimate for abnormally small values of the capacity of the cluster of the origin through the critical window.
\end{abstract}

\section{Introduction}
One of the benchmark models in the field of statistical mechanics is \textit{Bernoulli bond percolation}, a model of porous media introduced by Broadbent and Hammersley in 1957 \cite{broadbent1957percolation}: Each edge of $\mathbb Z^d$ is independently open with probability $p$, and closed with probability $1-p$. We call it $p$-percolation. It is known that there is a \textit{critical probability} $p_c \in (0,1)$ for $d\ge 2$, for above which the system \textit{percolates} and below which every connected cluster is finite almost surely. Recently, building on previous work by Kozma and Nitzan \cite{kozmareduction}, and AI-generated proof established that for $d\ge 2$ the phase transition is continuous. See \cite{blanc2026notes} for an improved argument and the history behind it. This was previously known only for $d=2$ \cite{harris1960lower,kesten74critical} and $d\ge 11$ \cite{hara1990mean,fitzner2017mean}.

We are interested in how the system behaves near criticality. Since connectivity plays a fundamental role in percolation, two natural observable are the \textit{one-arm} probability $\pi$ and the \textit{two point function} $\tau$. For $p$-percolation, these are defined by
\[
\pi_p(R) =\mathbf P_p(0\longleftrightarrow \partial \Lambda_R), \quad \tau_{p}(0,x)=\mathbf P_p(0\longleftrightarrow x),  
\]
where $\longleftrightarrow $ means that there is a path of open edges between the two endpoints, and $\partial \Lambda_R$ is the (internal) boundary of a box $\Lambda_{R}=[-R,R]^d\cap \mathbb Z^d$ centered at the origin. Additionally, the \textit{truncated versions} $\pi_p^{\mathrm{\mathrm{tr}}}, \tau_p^{\mathrm{tr}}(0,x)$ are defined by adding the additional condition  $0\centernot\longleftrightarrow \infty$, which is needed in the supercritical regime since the cluster of the origin is infinite with positive probability. 

At criticality, \textit{renormalization group theory} predicts that these observables should obey a power law in $R$. For critical \textit{site} percolation in $d=2$ on the triangular lattice, this prediction was proved to hold with exponent $\frac{5}{48}$ for the one-arm and with exponent $\frac{5}{24}$ for the two point-function, see \cite{lawler2002one, smirnov2001critical}. It is conjectured that the exponent of the one arm in $\mathbb Z^2$ should also be the same. We refer to \cite{duminil2021planar} for some bounds.

In intermediate dimensions, where the exponents are predicted to depend on the dimension, little progress has been made other than the recently established continuity of the phase transition.

 In high dimensions the situation seems better. It is conjectured that for $d>6$, the model is \textit{mean-field}, and the one arm should not depend on the dimension anymore. In \cite{kozma2011arm,fitzner2017mean} for the one arm and in \cite[Theorem 1.4]{fitzner2017mean} for the two-point function, for $d\ge 11$ it was proved that
\begin{equation}\label{eq:critical_one_arm}
 \pi_{p_c}(R) \asymp R^{-2}, \quad \tau_{p_c} (0,x) \asymp (1+|x|)^{2-d},
\end{equation}
where $f\asymp g$ means that there are some uniform constants such that $f\ge cg$ and $f\le Cg$. In particular, the exponent of the one arm does not depend on dimension anymore, confirming the above prediction. 

Renormalization group theory also predicts that, near criticality, there exists a \textit{correlation length}, for below which the system is \textit{still critical}. For our observables, and for $p<p_c$, this is defined as
\[
\xi^{-1}_{\mathrm{sub}}(p) = -\lim_{n\to \infty}\frac{1}{n} \log \pi_p(n)= -\lim_{n\to \infty}\frac{1}{n} \log \tau_p(0,ne_1),
\]
where $e_1=(1,0,...,0)$. In a similar way, we define $\xi^{-1}_{\mathrm{super}}(p)$ for $p_c<p< 1$, by the same two limits with $\pi_p^{\mathrm{tr}},\tau_{p}^{\mathrm{tr}}$ instead of $\pi_p,\tau_p$, respectively. We refer to \cite[Section 8]{grimmett1999percolation} for why both limits above exist and are equal. See also the introduction of \cite{gu2026diffusivity} for a discussion of other notions of correlation length. In $d=2$ and on the triangular lattice, this behavior was confirmed in \cite{smirnov2001critical,nolin2008near} with exponent $\frac{4}{3}$. 

In the case of high dimensions, the predicted exponent $\frac{1}{2}$ was confirmed in the sub-critical regime $p_c/2\le p<p_c$, in $\mathbb Z^d$ with $d\ge 11$ in \cite{hutchcroft2023high,chatterjee2023subcritical} for the one arm, 
\begin{equation}\label{eq:subcritical_truncated_onearm}
\begin{aligned}
c\pi_{p_c}(R) e^{-CR\sqrt{p_c-p}}\le \pi_p^{\mathrm{}}(R)\le C\pi_{p_c}(R) e^{-cR\sqrt{p_c-p}},
\end{aligned}
\end{equation}
and in \cite{hutchcroft2023high,panis2026reversing} for the two-point function (see also \cite{duminil2026random}), with a similar statement obtained by replacing the one-arm probability with the two-point function in the expression above. Importantly, the constants are uniform and depend only on the dimension. This established that, for $p<p_c$,
\[
\xi_{\mathrm{sub}}(p)\asymp \frac{1}{\sqrt{p_c-p}}.
\]
Clearly, for $R$ below that window, the exponential multiplying critical one arm in \eqref{eq:subcritical_truncated_onearm} is just a constant. Importantly, an expression like the one in \eqref{eq:subcritical_truncated_onearm} is clearly stronger than just calculating $\xi_{\mathrm{sub}}$.

Perhaps surprisingly, the supercritical version of \eqref{eq:subcritical_truncated_onearm} is still open to our knowledge for the truncated one arm. It is conjectured to behave as in \eqref{eq:supercritical_one_arm}, see for instance
\cite{gu2026diffusivity} and \cite{hutchcroft2020slightly}[(5.3)]. Our main result settles this conjecture.
\begin{theorem}\label{thm:main_theorem}
    Fix $p_0 \in (p_c,1)$. Assume $d\ge 12$. There exist $c,C \in (0,\infty)$ that depend only on $d,p_0$ such that, for any $p\in (p_c,p_0)$ and any $R\ge 1$,
    \[
    c\pi_{p_c}(R) e^{-C
    R\sqrt{p-p_c}}\le \pi_p^{\mathrm{tr}}(R)\le C\pi_{p_c}(R) e^{-cR\sqrt{p-p_c}},
    \]
    and consequently,
    \[
\xi_{\mathrm{super}}(p)\asymp  \frac{1}{\sqrt{p-p_c}}.
\]
\end{theorem}
In particular, our main Theorem shows that $\xi_{\mathrm{super}}(p_c+\eps)\asymp \xi_{\mathrm{sub}}(p_c-\eps)$.

\vspace{3mm}
\noindent\textbf{Our way to Theorem \ref{thm:main_theorem}.} Throughout the rest of the paper we write 
\[
\xi=\frac{1}{\sqrt{p-p_c}}.
\]
One of the main challenges in establishing a result like the one appearing in Theorem \ref{thm:main_theorem} through the critical window $\xi$ and at  supercriticality is to obtain a way to control disconnection events from deterministic sets in a \textit{uniform} way: The constants appearing in these results need to be uniform as $p\downarrow p_c$. Previous results established inequalities of this type by using observables like volume \cite[Theorem 1.1]{hutchcroft2023transience} and isoperimetry \cite[Theorem 2]{diskin2026supercritical}, although the constants involved become degenerate as $p\downarrow p_c $. 

The following notion of capacity, called $p$-capacity, was introduced in \cite{asselah2025capacity}. For any finite $A\subset \mathbb Z^d$ and $d\ge 11$,
\begin{equation}\label{eq:def_p_capacity}
\mathrm{pCap}(A) = \lim_{|z|\to \infty}\frac{\mathbf P_{p_c}(z\longleftrightarrow A)}{\tau_{p_c}(0,z)},
\end{equation}
\noindent where $z\longleftrightarrow A$ means that there is some open path between $z$ and some vertex in $A$. For an infinite set, we take the supremum over all finite subsets. In particular, the $p$-capacity of any infinite set is infinite, and it is always computed at $p_c$. 

The main conceptual contribution of this paper is the following disconnection estimate. We write $A\longleftrightarrow \infty$ if there is at least one vertex of $A$ that belongs to some infinite open cluster, and we use instead $\centernot\longleftrightarrow $ if there is none.  
\begin{proposition}\label{prop:many_touches_lemma}
    Assume $d\ge 11$. For any finite $A \subset \mathbb Z^d$ and $p_c\le q< 1 $,
    \[
    \mathbf P_{q} \big( A\centernot\longleftrightarrow \infty  \big) \le \bigg(\frac{1-q}{1-p_c}\bigg)^{\frac{\mathrm{pCap(A)}}{p_c}}
    \]
\end{proposition}
\noindent  
The proof is inspired by several ideas that have appeared before in several papers \cite{pete2008note,duminil2016new,hutchcroft2023transience,diskin2026supercritical}. The main innovation of this proposition is then that it controls disconnection in terms of an object of \textit{potential-theoretic} nature. Let $q$ be close to $p_c$ and set $\eps=q-p_c$. Our proposition shows that, with $c$ a constant that depends only on $d$,
\begin{equation}\label{eq:upper_bound_notinfinity_interlacements_like}
\mathbf P_q (A\centernot\longleftrightarrow \infty) \le e^{-c\eps \mathrm{pCap(A)}}.
\end{equation}

\noindent  This should be compared with \textit{Random Interlacements}, a percolation model with long-range correlations introduced in \cite{sznitman2010vacant} (see also \cite{drewitz2014introduction} for a nice introduction), where the probability that a set $A$ is avoided by the (unique) infinite component $\mathcal I^u$ at level $u$ is exactly $e^{-u\mathrm{Cap}(A)}$, where $\mathrm{Cap}$ denotes the \textit{Newtonian capacity}. 

\noindent Let $\mathcal C_p(0)$ be the connected cluster of $0$ in $p$-percolation. Proposition \eqref{prop:many_touches_lemma} will give us an effective way to control the probability that $\mathcal C_p(0)$ is not connected to infinity through the critical window. It will be particularly useful when the capacity of $\mathcal C_p(0)$ is large. What is left is to understand abnormally small values of $\mathrm{pCap}(\mathcal C_p(0))$ around the correlation length window.
\begin{proposition}\label{prop:lower_tail_capacity_origin}
Assume $d\ge 12$. There exist constants $\eps_0\in (0,1) $ and $ a,c,C,R_0\in (0,\infty)$, such that for any $p\in (p_c,p_c+\eps_0)$, any $L\in (\frac{a}{2}\xi,a\xi)$, and any integer $R\ge R_0$,
    \[
    \mathbf P_p\Big(\mathrm{pCap}\big(\mathcal C_p(0)\big)<cRL^3,0\longleftrightarrow \partial \Lambda_R\Big) \le C R^{-2} \exp(-cR/L).
    \]
\end{proposition}
\noindent 
Using $L\asymp \xi$ above already gives the correct order that we want inside the exponential. Importantly, the control above is for $p$-percolation. We remark that a similar statement to that of Proposition \ref{prop:lower_tail_capacity_origin} but concerning volume instead of $p$-capacity and at $p=p_c$ is known \cite[Theorem 4]{chatterjee2023subcritical}. Their result concerns a larger range of possible values for $L$, and also includes a sharp lower bound. The main reason our proposition only holds for such narrow values of $L$ is because we need to translate critical results to $p$-percolation through \textit{sprinkling}, for which we need to work in a window of order $ \xi$. At $p=p_c$, our result also holds for a larger window comparable to that of \cite[Theorem 4]{chatterjee2023subcritical}. We do not include this result in this paper for conciseness.

The proof of Proposition \ref{prop:lower_tail_capacity_origin} will follow from a multi-layer exploration process, which is inspired by \cite{kozma2011arm}. Each layer corresponds to the annulus $\Lambda_{(1+j)L}\setminus \Lambda_{jL}$. On each of these layers the typical value of the $p$-capacity that the cluster accumulates given that it is connected to the next layer is at least of order $L^4$, as we show in Lemma \ref{lem:annular_capacity_small}. The exploration process will be defined in such a way that the layers are \textit{roughly independent}, and thus we show that the number of annuli that contribute significantly to the $p$-capacity dominates a Binomial variable with parameter $\eta$ and $R/L$ trials, where $\eta $ is some uniform positive constant. Since each layer accumulates typically $L^4$ $p$-capacity and there are $R/L$ layers, and since the $p$-capacity is roughly additive for well-separated sets, we have that with exponentially high probability in $R/L$ the accumulated capacity is at least $\asymp \frac{R}{L}L^4=RL^3$. The polynomial term in front of the exponential accounts for the cost of the first connection from $0$ to $\partial \Lambda_L$.

\vspace{3mm}

\noindent\textbf{On the proof of Theorem \ref{thm:main_theorem}} 
The proof of the upper bound of Theorem \ref{thm:main_theorem} will then follow from combining the two propositions above and considering separately the cases in which the p-capacity of $\mathcal C(0)$ is small or large. In the first case we use Proposition \ref{prop:lower_tail_capacity_origin}, which already gives the correct order. 

 Note that directly applying Proposition \ref{prop:many_touches_lemma} to bound the remaining term misses the polynomial term in front. For this we will need the auxiliary result Lemma \ref{lem:exponential_moment_touches}, which is an exponential moment version of our proposition and also takes into account the randomness of $\mathcal C_p(0)$, and readily follows from Proposition \ref{prop:many_touches_lemma} and a standard sprinkling argument. 

The proof of the lower bound is significantly easier and previous results from the literature are enough to obtain it. The probability that the chemical distance from $0$ to $\partial \Lambda_R$ (defined as the minimum distance between all paths) is at most $t$ is lower bounded by $ R^{-2}e^{-cR^2/t}$ (see \eqref{eq:critical_chemical_distance_lower} and Lemma \ref{lem:supercritica_chemical_distance}). On the other hand, the probability of having a path of length at least $t$ and disconnected from $\infty$ is lower bounded by $\big(1-\mathbf P_{p}(0\longleftrightarrow \infty)\big)^{t+1}\ge e^{-c(p-p_c)t}$, where we used that $\mathbf P_p(0\longleftrightarrow \infty)\le C(p-p_c)$ \eqref{eq:supercritical_percolation_function}. We finally set $t=\min\{R\xi,R^2\}$.

The lower bound holds for $d\ge11$. See Remark \eqref{rem:why_only_works_d_12} for why the upper bound requires $d\ge 12$. 

\vspace{3mm}
\noindent\textbf{AI statement:} AI tools were used solely for grammatical and linguistic corrections during the final stage of manuscript preparation.

\section{Preliminaries}
Throughout the paper we use constants $c,C$, which are understood to be uniform and change from argument to argument. For vertices $x\in \mathbb Z^d$, we write $|x|=|x|_{\infty}$. For any two sets $A,B \subset \mathbb Z^d$,  $d(A,B)=\inf_{x\in A,y\in B}|x-y|$. For a finite set $A$, $|A|$ denotes its cardinality.

We introduce the Riesz capacity. $\mathrm{cap}_{d-4}(\emptyset)=0$. For any finite $A \subset \mathbb Z^d$,
\begin{equation}\label{eq:Riesz_capacity}
\mathrm{cap}_{d-4}(A) = \bigg[ \inf_{\mu \in P(A)} \sum_{x,y\in A}K(x,y) \mu (x) \mu (y) \bigg]^{-1} , \quad K(x,y) = (1+|x-y|)^{4-d},
\end{equation}
where $P(A)$ is the set of probability measures with support on $A$. For infinite $A$ we take the supremum over all finite subsets of A. Furthermore, for any two finite measures $\nu_1,\nu_2$, with possibly different supports $A_1,A_2$, we denote by
\[
\mathcal E(\nu_1,\nu_2) =\sum_{u\in A_1,v\in A_2 } K(u,v) \nu_1(u)\nu_2(v).
\]
We write $\mathcal E(\nu,\nu)=\mathcal E(\nu)$ for the \textit{energy} of the measure $\nu$. The following inequality will be useful, for any non-empty finite $A$, and a non-zero measure $\nu$ with support on $A$,
\begin{equation}\label{eq:lower_bound_capacity_energy}
\mathrm{cap}_{d-4}(A) \ge \frac{\nu (A)^2}{\mathcal E(\nu)}.
\end{equation}
We prove that for well-separated sets the Riesz capacity is roughly additive. 
\begin{lemma}\label{lem:capacity_well_separated_sets}
    Assume $d\ge 6$. There exists a constant $c\in(0,\infty)$ that depends only on $d$ such that for any family of $M\ge 1$ finite subsets of $\mathbb Z^d $ for which $d(A_i,A_j)\ge L|i-j|$ for any $i\ne j$ and $ \mathrm{cap}_{d-4}(A_i)\ge P$ with $0<P\le L^{d-4}$, we have
    \[
    \mathrm{cap}_{d-4}(\bigcup_{1\le i\le M} A_i) \ge cMP. 
    \]
\end{lemma}
\begin{proof}
For each $i$, let $\nu_i\in P(A_i)$ be the probability measure for which the infimum is attained in \eqref{eq:Riesz_capacity}, and let $\nu = \frac{1}{M}\sum_{i=1}^M \nu_i$. By the definition of capacity and our hypothesis $ \mathcal E(\nu_i)\le 1/P$. Then, by decomposing into diagonal and off-diagonal terms,
\[
\begin{aligned}
\mathcal E(\nu) &=\frac{1}{M^2} \sum_{i,j=1}^M \mathcal E(\nu_i,\nu_j)
\le  \frac{1}{MP} +\frac{1}{M^2}\sum_{i\ne j} \mathcal E(\nu_i,\nu_j)
\\ &\le \frac{1}{MP}+ \frac{1}{M^2}\sum_{i\ne j} \frac{1}{(1+L|i-j|)^{d-4}} 
\\ &\le \frac{1}{MP} + \frac{C}{M^2L^{d-4}} \sum_{k= 1}^{M-1}(M-k)k^{4-d}
\le \frac{C}{MP}.
\end{aligned}
\]
The proof is finished in view of \eqref{eq:Riesz_capacity} and the last inequality.
\end{proof}

The reason why we introduced the Riesz capacity is the following relation with $\mathrm{pCap}$. We refer to \cite{asselah2025capacity}[Proposition 1.6] and \cite{schapira2026high}[Corollary 1.2]. Assume $d\ge 11$. Then for any finite $A\subset \mathbb Z^d$,
\begin{equation}\label{eq:relation_riesz_pcap}
\mathrm{pCap}(A)\asymp \mathrm{cap}_{d-4}(A).
\end{equation}
The reason why the above inequality is useful in this paper is because calculating lower bounds for $\mathrm{pCap}$ for general sets seems challenging, while in the case of $\mathrm{cap}_{d-4}$ we can directly use the above variational formula.     

\noindent We now collect several percolation results that will be useful. For any set $A\subset \mathbb Z^d$, we denote by $\mathcal C_p^A(x)$ the connected cluster of $x$ restricted to $A$ in $p$-percolation, with the convention that it is equal to $\emptyset$ if $x\notin A$. In particular, we write $\mathcal C_p(0)=\mathcal C^{\mathbb Z^d}_p(0)$. We set
\[
\mathrm{Arm}_R =\{0\longleftrightarrow \partial \Lambda_R\}.
\]
\cite[Lemma 2.9]{gu2024random} Suppose $d\ge 11$. There exists $C\in (0,\infty)$ such that for any $p_c\le p \le p_c+R^{-2}$ and $R\ge 1$,
\begin{equation}\label{eq:supercritical_one_arm}
\mathbf P_p \big(\mathrm{Arm}_R\big) \le CR^{-2}. 
\end{equation}
As an immediate consequence, by taking $R\asymp \xi$, we obtain that
\begin{equation}\label{eq:supercritical_percolation_function}
\mathbf P_p(0\longleftrightarrow \infty) \le C(p-p_c).
\end{equation}

\noindent We denote by $d_{\mathrm{chem}}(x,A)$ the \textit{chemical distance}, defined as the minimum length of an open nearest-neighbor path from $x$ to the set $A$, with value $\infty$ when no such path exists. Combining \cite{chatterjee2023subcritical}[Theorem 2, (4)-(5)] with \eqref{eq:critical_one_arm} gives the following. Assume $d\ge 11$. There exist $C,c\in (0,\infty)$ such that for any $s,t\ge 1$ 
\begin{equation}\label{eq:critical_chemical_distance}
\mathbf P_{p_c} \Big(d_{\mathrm{chem}}\big(0,\partial \Lambda_s\big) \le t\Big) \le Cs^{-2} e^{-cs^2/t}
\end{equation}
 Additionally, there exists some constant $c'\in(0,\infty)$, such that if $t\ge  c's$,
\begin{equation}\label{eq:critical_chemical_distance_lower}
\mathbf P_{p_c} \Big(d_{\mathrm{chem}}\big(0,\partial \Lambda_s\big) \le t\Big) \ge cs^{-2} e^{-Cs^2/t}
\end{equation}

\noindent For any two increasing events $\mathcal A,\mathcal B$, we have the classical FKG inequality,
\begin{equation}\label{eq:FKG}\tag{FKG}
\mathbf P_p(A)\mathbf P_p(B)\le \mathbf P_p(A\cap B).
\end{equation}
 $\mathcal A \circ \mathcal B$ is the event in which there exist disjoint sets of edges \textit{witnessing} the occurrence of both events, respectively. If they are increasing, the BK inequality yields
\begin{equation}\label{eq:BK}\tag{BK}
\mathbf P_p(A\circ B)\le \mathbf P_p(A)\mathbf P_p(B),
\end{equation}
We refer to \cite{grimmett1999percolation} for a reference for the two last inequalities. We write $B(x,s)=x+\Lambda_s$.
\begin{lemma}\label{lem:supercritica_chemical_distance}
Assume $d\ge 11$. There exist $a,c,C\in (0,\infty)$ such that for any $p>p_c$, $s\ge1$, $1\le L \le a\xi$, and $1\le t\le L^2$,
\[
\mathbf P_p\big(d_{\mathrm{chem}}(x,\partial B(x,s))\le t\big) \le Cs^{-2} e^{-cs^2/t}.
\]
\end{lemma}

\begin{proof}
    Consider $p$-percolation and retain each open edge independently with probability $p_c/p$. This gives a critical configuration. On the event $d_{\mathrm{chem}}(x,\partial B(x,s))\le t$ in $p$-percolation, select one path $\gamma$ between $x$ and $\partial B(x,s)$ with at most $t$ edges. By sprinkling, the probability that this path is open in the $p_c$-percolation is $(p_c/p)^{|\gamma|}\ge (p_c/p)^{t}$. Consequently, 
    \[
    \bigg(\frac{p_c}{p}\bigg)^t\mathbf P_p\big(d_{\mathrm{chem}}(x,\partial B(x,s))\le t\big) \le \mathbf P_{p_c}\big(d_{\mathrm{chem}}(x,\partial B(x,s))\le t\big).
    \]
    Then, by \eqref{eq:critical_chemical_distance},
    \[
    \mathbf P_p\big(d_{\mathrm{chem}}(x,\partial B(x,s))\le t\big) \le \bigg(\frac{p}{p_c}\bigg)^t Cs^{-2} e^{-cs^2/t}.
    \]
    Finally, since $t\le L^2\le a^2\xi^2$ and $\xi=(p-p_c)^{-\frac{1}{2}}$, the factor $e^{C(p-p_c)t}$ is uniformly bounded and can be absorbed into the leading constant $C$.
\end{proof}
\noindent The \textit{two-point} function is defined as
\[
\tau_p^A(x,y) = \mathbf P_p(x\overset{A}{\longleftrightarrow} y),
\]
where $x\overset{A}{\longleftrightarrow} y$
means that there is an open nearest-neighbor path between $x$ and $y$ totally contained within $A$. When $A=\mathbb Z^d$, we just write $\tau_p(x,y)$. It is known that, for $d\ge 11$ and any $x,y\in \mathbb Z^d$,
\begin{equation}\label{eq:critical_two_point}
     \tau_{p_c}(x,y) \asymp\frac{1}{(1+|x-y|)^{d-2}}. 
\end{equation}
We denote by $\chi$ the susceptibility. For any $A\subset \mathbb Z^d$, and $x \in A$,
\[
\chi^A_{p}(x) = \sum_{y\in A}\tau^A_p(x,y), \quad \chi^A_{p} = \sup_{x\in A} \sum_{y\in A} \tau^A_p(x,y).
\]
We now prove a supercritical two-point function upper bound within an annulus of width comparable to the correlation length. We write $x\sim y$ if $x,y$ are neighbors.  
\begin{lemma}\label{lem:near_critical_two_point_annulus}
    Assume $d\ge 11$. There exist $C,a \in (0,\infty)$ such that for any $p\in(p_c,1)$, any $L \in [1,a\xi),r\ge 1$ and $x,y \in \Lambda_{L+r} \setminus \Lambda_{r-1}:=D$
    \[
    \mathbf P_{p}(x\overset{D}{\longleftrightarrow}y )\le \frac{C}{(1+|x-y|)^{d-2}}.
    \]
\end{lemma}
\begin{proof}
 First we obtain an upper bound on the critical susceptibility inside the annulus $D$. Let $\mathbb H=\{z:z_1\ge 0\}$ and $\mathbb H_k=\{z:z_1\ge k\}$, where $z=(z_1,...,z_d)$. By \cite{hutchcroft2023high}[Proposition 3.1], there exists some $C\in (0,\infty)$ such that
    \[
    \sup_{x\in \mathbb H}\sum_{z\in\partial \mathbb H}\mathbf P_{p_c} (z \overset{\mathbb H}{\longleftrightarrow}x)\le C.
    \]
    By translation invariance
    \begin{equation}\label{eq:upper_bound_susceptibility_half_space}
    \sup_{z\in\partial \mathbb H} \sup_{m\ge 0 } \sum_{y,y_1=m} \mathbf P_{p_c}(z\overset{\mathbb H}{\longleftrightarrow} y) \le C. 
    \end{equation}
    Consider now an open self-avoiding path between $x$ and $y$, and let $z$ be a vertex in this path with minimal first coordinate $z_1=k$. The vertex $z$ partitions the path into two parts that lie entirely within $\mathbb H_k$ and are edge-disjoint, and $z\in \partial \mathbb H_k$. Since such a vertex $z$ always exists, by the BK-inequality \eqref{eq:BK} we obtain
    \[
    \begin{aligned}
    \sum_{y,y_1=m}\mathbf P_{p_c}(x\overset{\mathbb H}{\longleftrightarrow} y) &\le  \sum_{y,y_1=m} \sum_{0\le k\le m\wedge x_1}\sum_{z\in \partial\mathbb H_k}
    \mathbf P_{p_c}(x\overset{\mathbb H_k}{\longleftrightarrow} z) \mathbf P_{p_c}(z\overset{\mathbb H_k}{\longleftrightarrow}y)
    \\
    &=  \sum_{0\le k\le m \wedge x_1}\sum_{z\in \partial\mathbb H_k}
    \mathbf P_{p_c}(x\overset{\mathbb H_k}{\longleftrightarrow} z) \sum_{y,y_1=m}\mathbf P_{p_c}(z\overset{\mathbb H_k}{\longleftrightarrow}y)
    \\
    &\le C(m+1)
    \end{aligned}
    \]
    where we used \eqref{eq:upper_bound_susceptibility_half_space} and translation invariance to obtain the last inequality. By summing over $0\le y_1\le L$ we arrive at
    \begin{equation}\label{eq:critical_susceptibility_sup}
    \sup_{x\in \mathbb H} \sum_{y,0\le y_1\le L} \mathbf P_{p_c} (x\overset{\mathbb H}{\longleftrightarrow} y) \le CL^2, \quad \chi^D_{p_c}=\sup_{x\in D}  \sum_{y\in D} \mathbf P_{p_c}(x\overset{D}{\longleftrightarrow} y) \le CL^2.
    \end{equation}
    To obtain the last inequality for each $y\in D$ we chose the closest face of $\partial \Lambda_{L+r}$, and see that $D$ is contained in a half space taking this face as a reference. We sum over depth $L$ to the inside, and over the $2d$ possible faces.
    
    We now translate our result to the slightly off-critical regime by using sprinkling. Let $q=\frac{p-p_c}{1-p_c}$ be the sprinkling parameter. Suppose that $x$ is connected to $y$ in $D$ in $p$-percolation. Either they are connected in $p_c$-percolation, or there is a self-avoiding path $\gamma$ that has an edge $(u,v)$ which is the first one to be closed in $p_c$-percolation when traversing $\gamma$ from $x$ to $y$. Then, the event that $x$ is connected to $y$ in $p$-percolation, given that they are disconnected in $p_c$-percolation can be upper bounded by the joint occurence of
    \[
    \{x\overset{D}{\longleftrightarrow} u \text{ in $p_c$-percolation}\} ,\quad \{(u,v) \text{ open in sprinkling}\} ,\quad\{v\overset{D}{\longleftrightarrow} y \text{ in $p$-percolation}\}.
    \]
    Since the three events above occur on disjoint edges, by the \eqref{eq:BK} inequality and a union bound over all possible combinations of $(u,v)$ and the connection event between $x$ and $y$ in $p_c$-percolation,
    \begin{equation}\label{eq:upper_bound_two_point_annulus}
    \tau^D_{p}(x,y) \le \tau_{p_c}^D(x,y)+q\sum_{u,v\in D,u\sim v}\tau_{p_c}^D(x,u) \tau_{p}^{D}(v,y). 
    \end{equation}
    Summing over $y$ gives
    \[
    \begin{aligned}
    \chi^D_p(x) &\le \chi^D_{p_c}(x) + q\sum_{u,v\in D,u\sim v} \tau_{p_c}^D(x,u) \chi^D_p(v) 
    \\
    &\le \chi^D_{p_c}(x) + q\chi_p^D \sum_{u,v\in D,u\sim v}\tau_{p_c}^D(x,u)
    \\
    &\le \chi_{p_c}^D(x)+q\chi_p^D (2d \chi_{p_c}^D(x)) \le \chi^D_{p_c}(x)(1+2dq\chi_p^D). 
    \end{aligned}
    \]
    By taking the supremum over $x\in D$ we obtain
    \[
    \chi^{D}_p\le \chi^D_{p_c} (1+2dq\chi_p^D),\quad   \chi_p^D\le \frac{\chi_{p_c}^D}{1-2dq\chi_{p_c}^D}. 
    \]
    Since $L\le a/\sqrt{p-p_c}$ and $\chi_{p_c}^D\le CL^2$ by \eqref{eq:critical_susceptibility_sup}, we can make $a$ small enough such that $1-2dq\chi_{p_c}^D\ge \frac{1}{2}$, so that
    \begin{equation}\label{eq:uupper_bound_offcritical_chi}
    \chi_{p}^D\le 2\chi_{p_c}^D.
    \end{equation}
    We use the framework on top of \eqref{eq:upper_bound_two_point_annulus}. Let $M= \max_{x,y\in D}(1+|x-y|)^{d-2}  \tau^D_p(x,y) $. Since $u\sim v$, the triangle inequality gives $\max\{1+|x-u|,1+{|v-y|}\}\ge (1+|x-y|)/2$. Then, by using the bounds on the critical two-point function \eqref{eq:critical_two_point}, we arrive at
    \[
    \tau^D_{p_c}({x,u}) \tau_p^D(v,y) \le C\frac{\tau_p^D(v,y)+M\tau^D_{p_c}(x,u)}{(1+|x-y|)^{d-2}}. 
    \]
    By substituting this bound into \eqref{eq:upper_bound_two_point_annulus} and using again \eqref{eq:critical_two_point},
    \[
    \begin{aligned}
    \tau^D_p (x,y) &\le \frac{C}{(1+|x-y|)^{d-2}} + Cq\sum_{u,v\in D,u\sim v} \frac{\tau_p^D(v,y)+M\tau^D_{p_c}(x,u)}{(1+|x-y|)^{d-2}}
    \\
    &\le \frac{C(1+q(\chi^D_{p}+M\chi_{p_c}^D))}{(1+|x-y|)^{d-2}} \le \frac{C(1+qL^2M)}{(1+|x-y|)^{d-2}},
    \end{aligned}
    \]
    where we used \eqref{eq:uupper_bound_offcritical_chi} and \eqref{eq:critical_susceptibility_sup} to obtain the last inequality. By taking the maximum over $x,y$ we obtain
    \[
    M\le C(1+qL^2M).
    \]
    Finally, since $qL^2\le qa^2\xi^2\le a^2/(1-p_c)$, by making $a$ small enough, we see that $M\le C$, which finishes the proof.
    
\end{proof}
\section{Disconnection through $p$-capacity}
\begin{proof}[Proof of Proposition \ref{prop:many_touches_lemma}]
    Let $\Lambda$ be some box such that $A$ is in the interior (does not touch the boundary). We define the sets
    \[
    U=\{x\in \Lambda: x\longleftrightarrow \partial \Lambda \text{ in $q$-percolation}\},\quad S =\Lambda\setminus U.
    \]
    Conditionally on $U$, all edges between $U$ and $S$ are closed in the same percolation configuration. Let $\mathrm{Piv}$ denote the number of closed pivotal edges whose opening creates a connection between $A$ and $ \partial \Lambda$. If $A\cap U\ne \emptyset$ then $\mathrm{Piv}=0$. Otherwise, $A\subset S$. Then
    \begin{equation}\label{eq:average_pivotal_vertices}
    \mathbf E_q[\mathrm{Piv}|U] =1_{\{A\cap U=\emptyset\}} \times \sum_{\substack{x\in S,y\in U\\ x\sim y}} \mathbf P_q(A\overset{S}{\longleftrightarrow} x).
    \end{equation}
    Fix some $U$ disjoint from $A$, and pick $z\in \Lambda^c$. By taking into account the first exit edge (x,y) from $S$ of an open path in $p_c$-percolation starting in $A$, with one endpoint in $S$ and the other in $U$, we have 
    \[
    \begin{aligned}
    \mathbf P_{p_c} (A \longleftrightarrow z) 
    \le p_c \sum_{\substack{x\in S,y\in U\\ x\sim y}} \mathbf P_{p_c} (A\overset{S}{\longleftrightarrow}x) \tau_{p_c}(y,z).
    \end{aligned}
    \]
    where we used the \eqref{eq:BK} inequality. Divide both sides by $\tau_{p_c}(0,z)$ and send $|z|\to\infty$. Since $y\in \Lambda$, by \cite[Theorem 1.4]{fitzner2017mean} we have that $\tau_{p_c}(y,z)/\tau_{p_c}(0,z)\to 1$. Then, by the definition of $p$-capacity \eqref{eq:def_p_capacity},
    \[
    \mathrm{pCap}(A)\le p_c\mathbf E_q[\mathrm{Piv}|U],
    \]
    which gives the estimate
    \[
    \begin{aligned}
        \mathbf E_q[\mathrm{Piv}] =\mathbf E_q\big[\mathbf E_q[\mathrm{Piv}|U]1_{\{ U\cap A = \emptyset \}}\big] \ge \frac{\mathrm{pCap(A)}}{p_c} \mathbf P_{q} (A\centernot\longleftrightarrow \partial \Lambda)
    \end{aligned}
    \]
    We set $f(q)=\mathbf P_q(A\centernot\longleftrightarrow \partial \Lambda)$. By Russo's formula and the last inequality,
    \[
    -f'(q) = \frac{1}{1-q} \mathbf E_q[\mathrm{Piv}] \ge \frac{\mathrm{pCap}(A)}{p_c(1-q)} f(q), 
    \]
    which translates to
    \[
    f(q)\le f(p_c) \bigg(\frac{1-q}{1-p_c}\bigg)^\mathrm{pCap(A)/p_c}\le \bigg(\frac{1-q}{1-p_c}\bigg)^\mathrm{pCap(A)/p_c}.
    \]
    The proof is finished by making $\Lambda \uparrow \mathbb Z^d$.
\end{proof}

Let $A\subset \mathbb Z^d$ be a finite set. We denote by $T_{q} (A)$ the number of edges $(u,v)$, with $u\in A,v\notin A$, such that $v\overset{\mathbb Z^d\setminus A}\longleftrightarrow \infty$ in $q$-percolation. Proposition \ref{prop:many_touches_lemma} will readily give the following estimate.
\begin{corollary}
    Assume $d\ge 11$. There exist $c,\eps_0$ that depend only on $d$ such that for any $q\in (p_c,p_c+\eps_0)$ any $\gamma\ge 0$, and any finite $A\subset \mathbb Z^d$,
     \[
     \mathbf E_q\big[e^{\gamma T_q(A)}\big] \ge e^{c\gamma(q-p_c)\mathrm{pCap}(A)}
     \]
\end{corollary}
\begin{proof}
    Conditionally on percolation in $A^c$, the set $A$ is disconnected from $\infty$ if and only if all the edges counted in $T_q(A)$ are closed. Then, by applying Proposition \ref{prop:many_touches_lemma},
    \[
    \mathbf E_q\big[(1-q)^{T_q(A)}\big] = \mathbf P_q(A\centernot \longleftrightarrow \infty) \le e^{-c(q-p_c)\mathrm{pCap}(A)}.
    \]
    By Jensen's inequality, 
    \[
    \mathbf E_q[T_q(A)]\ge c(q-p_c)\mathrm{pCap}(A),
    \]
    for $\eps_0$ small enough. Applying Jensen's inequality once again, we obtain
    \[
    \mathbf E_q\big[e^{\gamma T_q(A)}\big] \ge e^{\gamma c(q-p_c)\mathrm{pCap}(A)},
    \]
    and the proof is finished.
\end{proof}

\noindent We now prove the inequality that is going to be used in the proof of Theorem \ref{thm:main_theorem}.
\begin{lemma}\label{lem:exponential_moment_touches}
Assume $d\ge 11$. 
    There exist $c,\eps_0\in (0,\infty)$ such that for any $p\in (p_c,p_c+\eps_0)$ and any increasing family of subsets $\mathcal H$,
     \[
     \mathbf E_p\Big[e^{c(p-p_c)^2 \mathrm{pCap}\big(\mathcal C_p(0)\big)}, 0\centernot\longleftrightarrow \infty, \mathcal C_p(0)\in \mathcal H\Big] \le \mathbf P_p(\mathcal C_p(0) \in \mathcal H).
     \]
\end{lemma}

\begin{proof}
Let $q=\frac{p_c+p}{2}$. We denote by $U$ the set of vertices connected to infinity in $q$-percolation. Fix a finite set $A$ with $0\in A$, and reveal $q$-percolation inside of $A^c$. Then, $A\cap U=\emptyset$ if and only if all the edges counted in $T_q(A)$ are $q$-closed. On this event, the vertices counted in $T_q(A)$ lead into $U$. Then, under the event $\mathcal C^{U^c}_p(0)=A$, these edges need only to be $q$-closed, and all the remaining edges leading to $A$ should be $p$-closed. Furthermore, all vertices in $A$ should be connected in $p$-percolation. By independence, and taking into account the value of the sprinkling parameter,
\[
\begin{aligned}
\mathbf P_p\big(\mathcal C^{U^c}_p(0)=A\big) &= \mathbf P_p\big(\mathcal C_p(0)=A\big) \mathbf E_q\bigg[\bigg(\frac{1-q}{1-p}\bigg)^{T_q(A)}\bigg],
\\
&\ge \mathbf P_p(\mathcal C_p(0)=A) e^{c(p-p_c)^2\mathrm{pCap}(A)},
\end{aligned}
\]
where we used that $\log \frac{1-q}{1-p} \ge p-q =(p-p_c)/2$. By summing over all finite $A$ that include the origin,
\[
\begin{aligned}
\mathbf E_p\big( e^{c(p-p_c)^2\mathrm{pCap}(\mathcal{C}_p(0))} ,0\centernot\longleftrightarrow \infty,\mathcal C(0)\in \mathcal H\big) &\le  \mathbf P_p\big(\mathcal C_p^{U^c}(0)\in \mathcal H,|\mathcal C_p^{U^c}(0)|<\infty\big) 
\\
&\le \mathbf P_p(\mathcal C_p(0)\in\mathcal H),
\end{aligned}
\]
where the last inequality follows from $\mathcal C^{U^c}_p(0) \subset \mathcal C_p(0)$ and the fact that $\mathcal H$ is increasing.
\end{proof}

\begin{remark}\label{eq:remark_many_touches}
    The object that appears to the right of \eqref{eq:average_pivotal_vertices} is not new. For $A=\{0\}$ and $0\in S$, multiplying the right-hand side by $q$ gives $\varphi_q (S)$, as defined in \cite{duminil2016new}.
\end{remark}

\section{p-Capacity lower tail estimate and the proof of Proposition \ref{prop:lower_tail_capacity_origin}}\label{sec:lower_tail_estimate_capacity}
Throughout this section we assume $d\ge 12$, $0<\eps=p-p_c<\eps_0$, and $a\xi/2<L<a\xi$, as in Proposition \ref{prop:lower_tail_capacity_origin}. Let $D= \Lambda_{r+L} \setminus \Lambda_{r-1}$ be an annulus, and  
\[
O=\partial \Lambda_{r+L}, \quad I=\partial \Lambda_{r}, 
\]
On $I$ we fix some arbitrary equivalence class. We refer to its equivalence classes the \textit{wiring} classes. Let $S$ be an arbitrary (possibly empty) set of vertices of $I$, which we call the \textit{seed}. For $v\in D$, we define the height $h(v)=|v|_{\infty}-r$ and the weight
\[
w(v) = \frac{(1+h(v))^2}{(1+L)^2}.
\]
We introduce a \textit{weighted} exploration process. 
    \begin{enumerate}
        \item Fix an arbitrary queue ordering (priority) for wiring classes and vertices in $I$.
        Start by activating all the vertices of $S$ and their wiring classes, and add them to the queue. Activated vertices are eligible as roots. Activated roots are not yet discovered. Each of the activated classes will be explored in order, and each of the vertices in these wiring classes will also be explored in order. Edges with both endpoints in $I$ are not available for exploration.
        
        \item Once the turn of a root vertex comes, start by discovering it and explore the cluster connected to this vertex in $D$: explore open edges one at a time (in some predetermined order), with one vertex in the already explored cluster and one that is still not explored (by any of the previous roots). If the edge is open, add it and the other endpoint to the tree. This endpoint is considered discovered. In this way any explored vertex has only one parent. Closed and already explored edges are not available for exploration later.

        \item  If an open edge leads to a vertex in $I$, activate its entire wiring class if it has not already been activated (add to the queue). Add neither the vertex nor the edge leading to it to the current tree, and make this edge unavailable for exploration later.  All the vertices in this newly activated wiring class are now eligible as roots, and are not considered discovered. They will be discovered and chosen as roots when their turn in the queue comes.
        
        \item The exploration of the next vertex in the wiring class starts when there are no more vertices available for exploration for the current root. We continue with the next wiring class once exploration with the roots in the current class has finished.

        \item The process is stopped either when there are no more available roots to be discovered and no wiring classes in the queue, or when the sum of the weights of the discovered vertices is at least $\delta L^4$ (for which the last component may be incomplete), for some $\delta$ to be determined later.  
    \end{enumerate}
    We denote by $A$ the subset of the annulus $D$ \textit{reachable} from vertices in $S$ by open edges with at least one endpoint outside of $I$ and jumps between vertices in the same wiring classes. Note that, without the threshold $\delta L^4$, the entire set $A$ is discovered by the exploration process. 
    
    Importantly, all explored components are disjoint trees, and a root is always in $I$. Every other vertex has a unique parent. We denote by $F$ the set of vertices discovered until the exploration process stops, and let
    \[
    W:= \sum_{v\in F} w(v)\le \delta L^4+1:=L_*,
    \]
    where the last inequality follows from the fact that the weights are at most $1$, and vertices are added one at a time. 
    
    Our next Lemma bounds the probability that the exploration process reaches the outer boundary. 
    \begin{lemma}\label{lem:exploration_crosses_annulus}
    There is some uniform constant $C$ such that for any wiring,  
    \[
    \mathbf P_p( F\cap O\neq \emptyset)\le C(\delta +L^{-4}).
    \]
    \end{lemma}
    \begin{proof}
    We denote by $K_{s,t}$ the set of vertices $v$ with $L/4\le h(v)\le 3L/4$  that have some descendant in the same tree at distance at least $s$ within at most $t$ steps.  We define $K_{L/8,\infty}$ in a similar way, this time with no restriction over the descendants (no restriction on the number of steps). Denote by $\mathcal D_v$ the exploration history $\sigma$-algebra at the discovery of $v$. The edges not discovered until then are independent. Then
    \[
    \begin{aligned}
    \mathbf P_p (v\in K_{s,t}|\mathcal D_v)&\le \mathbf P_p\big(d_{\mathrm{chem}} (v,\partial B(v,s)) \le t \big)
    \\
    &\le Cs^{-2} \exp(-cs^2/t),
    \end{aligned}
    \]
    where we used Lemma \ref{lem:supercritica_chemical_distance} to obtain the last inequality. Since $w(v)$ is lower bounded by a uniform constant if $v$ is at distance $L/4$ from both $I,O$, we have that the number of vertices of $F$ at distance at least $L/4$ from both $I$ and $O$ is $\le CL_*$. Together with a union bound, by summing over discovery times, we have
    \[
    \mathbf E_p\big[|K_{s,t}|\big] \le CL_* s^{-2}\exp(-cs^2/t), 
    \]
    and by Markov's inequality
    \begin{equation}\label{eq:upepr_bound_proba_many_bad_vertices}
    \mathbf P_p(|K_{s,t}|>N) \le \frac{CL_*}{Ns^2} \exp(-cs^2/t).
    \end{equation}
    By using the exact same argument, but this time using \eqref{eq:supercritical_one_arm} instead, for some fixed small $c$, we obtain
    \[
    \mathbf E_p\big[|K_{L/8,\infty}|\big] \le CL_* \mathbf P_p(\mathrm{Arm}_{cL/8})\le CL_* L^{-2}, 
    \]
    and by Markov's inequality
    \begin{equation}\label{eq:upepr_bound_proba_many_bad_vertices_first_scale}
    \mathbf P_p(|K_{L/8,\infty}|>N) \le \frac{CL_*}{NL^{2}}. 
    \end{equation} 
    For $i\ge 0$, we choose the scales
    \[
    s_i= c'2^{-i/4} L  ,\quad t_i= 2^{-i}L^2,\quad N_{i}= t_{i+1},
    \]
    where $c'$ is some constant to be determined later. We claim that
    \[
    \{ F\cap O\ne \emptyset\} \subset \{|K_{L/8,\infty}|>L^2\}\cup  \bigcup_{i,t_i\ge 1} \{|K_{s_i,t_i}|>N_i\}. 
    \]   
    Under the event $F \cap O \ne \emptyset$ there is some descending path $v_0,...,v_n$, with $|v_0-v_n|\ge L/3$ totally contained within $\Lambda_{r+3L/4}\setminus \Lambda_{r+L/4-1}$. Suppose none of the events on the right side of our inclusion holds. Since $|K_{L/8},\infty|\le L^2$, there must exist $j_0\le L^2=t_0$ such that $|v_{j_0}-v_n|\le L/8$. Indeed, if $n\le L^2$ we are done by taking $j_0=n$. Otherwise at least one of the first $\lfloor L^2\rfloor +1$ first vertices does not belong to $K_{L/8,\infty}$, which means that this vertex does not have descendants at a distance $L/8$, and since $v_n$ is a descendant of this vertex we are done. 
    
    We now construct the sequence recursively. Suppose that $j_i$ is given such that $j_i\le t_i$. Since $|K_{s_i,t_i}|\le N_i=t_{i+1}$, there exists $j_{i+1}\le t_{i+1} $ such that $|v_{j_i}-v_{j_{i+1}}|\le s_{i}$. Indeed, if $j_i\le N_i$, then just choose $j_{i+1}=j_i$. Otherwise, among the first $\lfloor N_i\rfloor +1$ vertices of the path there exists one vertex that does not belong to $K_{s_i,t_i}$, which means that it has no descendants within at most $\le t_i$ steps and at distance $s_i$. Since $v_{j_i}$ is its descendant, we must have that their distance is at most $s_i$. 

    By iterating over all $i$ until we reach $j_i=0$, applying the triangle inequality and making $c'$ small, we obtain
    \[
    |v_0-v_n| \le \frac{L}{8} + \sum_{i\ge 0} s_i \le \frac{L}{4},
    \]
    contradicting $|v_0-v_n|\ge L/3$. This finishes the proof of the claim. Finally, by substituting the correct scales into \eqref{eq:upepr_bound_proba_many_bad_vertices_first_scale} and \eqref{eq:upepr_bound_proba_many_bad_vertices} and applying a union bound, we obtain
    \[
    \begin{aligned}
    \mathbf P_p(F\cap O\ne \emptyset) &\le \frac{CL_*}{L^4} + \sum_{i,t_i\ge 1} \frac{CL_*}{N_is_i^2} \exp(-cs_i^2/t_i) 
    \\
    &\le \frac{CL_*}{L^4} + \frac{C L_*}{L^4}\sum_{i,t_i\ge 1}  2^{3i/2} e^{-c 2^{i/2}}
    \\
    &\le C\frac{L_*}{L^4}.
    \end{aligned}
    \]
    and the proof is finished by replacing with the value of $L_*$.
    \end{proof}  \begin{lemma}\label{lem:supercritical_expected_energy}
   Define the measure $\nu(v)=w(v)1_{\{v\in F\}}$. Then
    \[
    \mathbf E_{p}\big[\mathcal E(\nu)\big] \le CL_* + CL^{-4} L_*^{2}. 
    \]
    \end{lemma}
    \begin{proof}
        We start by considering vertices that are discovered through the same root vertex. For $u,v$ and $z$ we denote by $\mathcal T(z,u,v)$ the event that $u,v$ are discovered on the same tree and have last common ancestor $z$. Denote by $\mathcal D_z$ the exploration history $\sigma$-algebra up to the discovery of $z$. Conditioned on $\mathcal D_z$, that $z$ is the last common ancestor of $u,v$ means that $u\longleftrightarrow z$ and $v\longleftrightarrow z$ using disjoint undiscovered edges.  By monotonicity, the BK inequality, and Lemma \ref{lem:near_critical_two_point_annulus},
        \[
        \mathbf P_{p}[\mathcal T(z,u,v)|\mathcal D_z] \le C \big(1+|z-u|^{d-2}\big)^{-1}\big(1+|z-v|^{d-2}\big)^{-1}. 
        \]
        A simple calculation shows that, for any $u,z\in D$ we have $w(u)\le w(z)(1+|u-z|)^2 $. Then, by bounding $w(v)\le 1$, the energy contribution of the vertices with common ancestor $z$ can be upper bounded by
        \begin{equation}\label{eq:upper_bound_pair_same_parent}
        \begin{aligned}
            \sum_{\substack {u,v\in D}} w(u)&w(v) K(u,v) \mathbf P_p\big[\mathcal T(z,u,v)|\mathcal D_z\big] 
            \\
            &\le C w(z) \sum_{u,v\in D} (1+|u-z|)^{4-d}\big(1+|z-v|^{d-2}\big)^{-1} (1+|u-v|)^{4-d}   
            \\
            &\le Cw(z)\sum_{u\in D} (1+|u-z|)^{10-2d}  \le  Cw(z) \sum_{1\le k\le \infty} k^{9-d} \le Cw(z). 
        \end{aligned}
        \end{equation}
        where we used that the last sum is finite for $d> 10$. We now sum the previous conditional estimate over the discovery times. Since $L_*$ bounds the sum of weights in $F$, the energy contribution to $\mathbf E_p[\mathcal E(\nu)]$ of pairs of vertices belonging to the same tree is upper bounded by $CL_*$.
        
        We now calculate the energy between vertices in different trees. Let $\mathcal H$ denote the $\sigma$-algebra at the completion of a fixed tree. Suppose that $v$ is discovered in some different tree later and that $h(v)\ge 5$. Since this implies the one arm event around a box of sidelength $ h(v)/4$ centered at $v$, using undiscovered edges by $\mathcal H$, by \eqref{eq:supercritical_one_arm} we have
\begin{equation}\label{eq:weighted_discovery}
        w(v) \mathbf P_{p} \big(v \text{ discovered later}|\mathcal H\big) \le C \frac{(1+h(v))^2}{(1+L)^2}  \times \frac{1}{1+h^{2}(v)}\le CL^{-2}. 
        \end{equation}
        For $h(v)<5$, the weight already gives uniformly the desired order, and thus the above final bound holds for any such $v$. Let $s=\lfloor L^{1/2}\rfloor$. Fix some $u$. We have
        \[
        \begin{aligned}
        \mathbf E_p\bigg[ \sum_{\substack{\\d(v,u)\le s}} w(u)&w(v) K(u,v)1_{\{u \text{ discovered in last tree, $v$ discovered later}\}}|\mathcal  H \bigg] 
        \\&\le C w(u) \sum_{d(v,u)\le s} K(u,v) \mathbf E_p
        \bigg[w(v)1_{\{v \text{ discovered later\}}}|\mathcal H \bigg]
        \\ 
        &\le Cw(u) L^{-2} \sum_{d(v,u)\le s} (1+|u-v|)^{4-d} \le Cw(u) L^{-2} s^4
        \\
        &\le Cw(u), 
        \end{aligned}
        \]
        where we used \eqref{eq:weighted_discovery} and set $s=\lfloor L^{1/2}\rfloor$. At completion times, summing over $u$ on this last tree, we have the upper bound $C\mathbf E_p[W]\le CL_*$. For vertices that are at a distance larger than $s$, if $d\ge 12$,
        \[
        K(u,v) \le C s^{4-d}\le CL^{(4-d)/2} \le C L^{-4},
        \]
        Then,
        \[
         \sum_{\substack{u ,v\in F\\d(v,u)> s}} w(u)w(v) K(u,v) \le CL^{-4} \sum_{u,v \in F} w(u)w(v)\le CL^{-4} L_*^2.
        \]
        The proof is finished by combining the three different contributions.
     \end{proof}

\begin{remark}\label{rem:why_only_works_d_12}
    The main reason why Theorem \ref{thm:main_theorem} only works for $d\ge 12$ in its current form even when several important inputs are also known for $d=11$, is the energy calculation in the last step of the last Lemma, where we needed to bound the energy contribution of vertices in different trees. We believe the proof works for lower $d$ with a more elaborate definition of the weights. 
\end{remark}

The following annular lemma is the final piece before proving Proposition \ref{prop:lower_tail_capacity_origin}.
\begin{lemma}\label{lem:annular_capacity_small}
    For any $\eta \in (0,1)$ there exists $b\in (0,\infty)$ such that for any wiring, 
    \[
    \mathbf P_p \big(A\cap \partial \Lambda_{L+r} \neq \emptyset , \mathrm{cap}_{d-4} (A)\le bL^4 \big) \le \eta.
    \]
\end{lemma}
\begin{proof}
    Suppose first that the exploration process is stopped because we reached the weight threshold. Then $W\ge \delta L^4$. Since $F\subset A$, by monotonicity of the capacity and \eqref{eq:lower_bound_capacity_energy},
    \[
    \mathrm{cap}_{d-4}(A) \ge \mathrm{cap}_{d-4}(F)\ge W^2/\mathcal E(\nu).
    \]
    Then, on the event $\mathrm{cap}_{d-4}(A)\le bL^4$, we have that $\mathcal E(\nu)\ge (\delta^2/b)L^4$. Then, by Markov's inequality and Lemma \ref{lem:supercritical_expected_energy},
    \[
    \begin{aligned}
    \mathbf P_p(W\ge \delta L^4, \mathrm{cap}_{d-4}(A)\le bL^4) &\le \frac{Cb}{\delta^2 L^4} (L_*+L^{-4}L_*^2). 
    \end{aligned}
    \]
    Now suppose the threshold is not reached, which means that the explored set is then the entire wired cluster. Since we have a crossing by hypothesis we can apply Lemma \ref{lem:exploration_crosses_annulus} to get the upper bound $C(\delta+L^{-4})$ in this case. A union bound then gives
    \[
    C(\delta+L^{-4})+\frac{Cb}{\delta^2 L^4} (L_*+L^{-4}L_*^2).
    \]
    Since every non-empty set has capacity at least $1$, under the event that there is some crossing if $bL^4<1$, our joint event never occurs. We make $0<b\le \delta$. If $L^{-4}\le b$, then the last expression is upper bounded by
    \[
    \le C\big(\delta+ b/\delta\big),
    \]  
    The proof is finished by making $\delta,b$ small enough, in that order.  
\end{proof}
Finally, we transfer the previous annular capacity estimate to the full box.

\begin{proof}[Proof of Proposition \ref{prop:lower_tail_capacity_origin}]
    If $R<4L$, our Proposition holds by \eqref{eq:supercritical_one_arm}. Then, it is enough to assume that $R\ge 4L$. We use the same framework as in the definition of the exploration process with $r_j=j_L$, and we define $I_j,O_j,D_j,A_j$.
    
    Let $D_j=\Lambda_{(j+1)L}\setminus \Lambda_{jL-1}$, for $j\ge 1$. Let $\mathcal F_j$ be the $\sigma$-algebra of all edges with both endpoints in $\Lambda_{jL}$ and let
    \[
    A_j = \mathcal C^{\Lambda_{(j+1)L}}_p(0) \cap D_j.
    \]
    We choose some wiring conditioned on $\mathcal F_j$. We take $I_j=\partial \Lambda_{jL}$ and $O_j=\partial \Lambda_{(j+1)L}$. Two vertices in $I_j=\partial \Lambda_{jL}$ are in the same wiring class if they are connected by an open path totally contained within $\Lambda_{jL}$. The seeds $S_j$ are given by $\mathcal C^{\Lambda_{jL}}_p(0) \cap \partial \Lambda_{jL}$. Set 
    \[
    \mathcal G_j = \{A_j\cap \partial \Lambda_{(j+1)L}\ne \emptyset ,\mathrm{cap}_{d-4}(A_j) \le  bL^4 \} ,\quad  
    \mathcal N_k:=\sum_{\substack{1\le j\le k\\j \text{ odd}}} 1_{\mathcal G_j}.
    \]
    By Lemma \ref{lem:annular_capacity_small}, for every $j\ge 1$, 
    \[
    \mathbf P_p(\mathcal G_j|\mathcal F_j)\le \eta.
    \]
    Then, by possibly expanding the probability space $\mathbf P_p$, we have domination: Conditionally on $\mathcal F_1$,
    \[
     \mathrm{Bin} (\lceil k/2\rceil,\eta) \succcurlyeq\mathcal N_k,
    \]
    where $\mathrm{Bin}(j,\eta)$ denotes a binomial random variable with parameter $\eta$ and $j$ trials, and $\succcurlyeq$ denotes stochastic domination. Fix $\eta=\frac{1}{4}$. By concentration of binomial variables,
    \begin{equation}\label{eq:conditional_concentration_layers}
    \mathbf P_p\Big(\mathcal N_k > \frac{\lceil k/2\rceil}{2}\Big|\mathcal F_1 \Big) \le \exp\big(-c\lceil k/2\rceil\big).
    \end{equation}
    Under the event $\mathrm{Arm}_R$, every annulus inside of $\Lambda_R$ is crossed. Then, if $\mathcal G_j$ does not occur, $\mathrm{cap}_{d-4}(A_j)>bL^4$. Additionally, under the event $\mathcal N_k\le \frac{\lceil k/2\rceil}{2}$ with $k=\lfloor R/L \rfloor-2$, we have that $\mathrm{cap}_{d-4}(A_j)>bL^4$ for at least $\lceil k/2\rceil/2$ indices. Since these are well-separated sets with gaps of size $L$ and belong to $\mathcal C(0)$, we may apply Lemma \ref{lem:capacity_well_separated_sets} and \eqref{eq:relation_riesz_pcap}, under the two events in consideration, 
    \[
    \mathrm{pCap}\big(\mathcal C_p(0)\big)\ge c \mathrm{cap}_{d-4} \big(\mathcal C_p(0)\big)  \ge cRL^3,
    \]
    Finally, 
    \[
    \begin{aligned}
    \mathbf P_p\big(\mathrm{pCap}(\mathcal C_p(0))<cRL^3, \mathrm{Arm}_R\big) &\le \mathbf P_p \bigg(\mathcal N_k>  \frac{\lceil k/2\rceil}{2}, \mathrm{Arm}_L \bigg)
    \\
    &\le \pi_p(L) e^{-cR/L} \le CL^{-2}\exp(-cR/L),
    \end{aligned}
    \]
    where we used \eqref{eq:conditional_concentration_layers} and \eqref{eq:supercritical_one_arm}. The proof is finished by multiplying and dividing by $R^2$, and absorbing the term $R^2/L^2$ into the exponential.
 \end{proof}

\section{Proof of main theorem}
\begin{proof}[Proof of Theorem \ref{thm:main_theorem}]
    \textbf{Upper bound:}
    We denote by $\eps=p-p_c$. Assume first that $p\in (p_c,p_c+p')$ with $p'>0$ small enough such that all our auxiliary results hold. Let $L=b\xi$ and $$t=cRL^3$$ with fixed $b\in (a/2,a)$, and $c,a$ as in Proposition \eqref{eq:lower_bound_capacity_energy}. By \eqref{eq:supercritical_one_arm}, if $R<L$, the theorem readily follows. Then, we just consider $R\ge L$. By decomposing the capacity at threshold $t$,
    \[
    \begin{aligned}
    \pi^{\mathrm{tr}}_p(R) &\le  \mathbf P_p\big(\mathrm{pCap}\big(\mathcal C_p(0)\big)<t, \mathrm{Arm}_R \Big)+ \mathbf P_p\big(\mathrm{pCap}\big(\mathcal C_p(0)\big)\ge t, \mathrm{Arm}_R,0 \centernot\longleftrightarrow \infty  \Big) 
    \\ &\le  C \pi_{p}(R) \exp(-cR/\xi) + \pi_p(R)e^{-c\eps^2 t}, 
    \end{aligned}
    \]
    where we applied \eqref{prop:lower_tail_capacity_origin} and the exponential Markov inequality together with \eqref{lem:exponential_moment_touches}, and substituted the value of $L$ directly. Since $R\ge L$, by \eqref{eq:supercritical_one_arm},
    \[
    \mathbf P_p(\mathrm{Arm}_R) \le \mathbf P_p(\mathrm{Arm}_L) \le CL^{-2},
    \]
    and then, by substituting with the value of $t$,
   \[
   \pi_p^{\mathrm{tr}}(R)\le C L^{-2}\exp(-cR/\xi).
   \] 
   To finish the proof, we multiply and divide by $R^2$, and absorb the term $R^2/L^2$ into the exponential, and use \eqref{eq:critical_one_arm}. For $p\ge p'+p_c$, we just extend our result by using supercritical sharpness of the phase transition \cite{diskin2026supercritical}: uniformly in $p_c+p'\le p\le p_0$, $\pi^{\mathrm{tr}}_{p}(R)\le Ce^{-cR} $. The bound follows by multiplying by $R^2/R^2$, by absorbing the term $R^2$ into the exponential, and using \eqref{eq:critical_one_arm}.

    \textbf{Lower bound:} Let $\gamma$ be some self-avoiding nearest-neighbor path with at most $t$ edges, for some $t$ to be determined later. Then, since the events $\{x\centernot\longleftrightarrow \infty\}$ are decreasing, by \eqref{eq:FKG}
    \[
    \mathbf P_p(\gamma \centernot \longleftrightarrow \infty) \ge (\mathbf P_p(0\centernot\longleftrightarrow \infty))^{|\gamma|+1}.
    \]
    Since $\mathbf P_p(0\longleftrightarrow \infty)\le C \eps $ by \eqref{eq:supercritical_percolation_function}, we have 
    \begin{equation}\label{eq:lower_bound_path_not_connected}
    \mathbf P_p(\gamma \centernot \longleftrightarrow \infty) \ge (1-C \eps)^{t+1} \ge ce^{-C \eps t},
    \end{equation}
    if $1-C(p-p_c)>1/2$. We assume for now that $0<p-p_c<p'$ for $p'$ small enough that the latter holds.
    Now, let $\gamma_1,...,\gamma_n$ be some deterministic ordering of all the self-avoiding nearest-neighbor paths between $0$ and $\partial \Lambda_R$ of length at most $t$. Denote by $\mathcal A_i$ the event $\gamma_i$ is open. By \eqref{eq:FKG},
    \[
    \mathbf P_p(\gamma_i \text{ first open path},\gamma_i \centernot\longleftrightarrow \infty|\mathcal A_i)\ge \mathbf P_p(\gamma_i \text{ first open path}|\mathcal A_i) \mathbf P_p(\gamma_i \centernot\longleftrightarrow \infty|\mathcal A_i)
    \]
    where $\gamma_i$ first open path means that all paths $\gamma_j$ with $j<i$ are not open, and $\gamma_i$ is open. Since $\gamma_i \centernot \longleftrightarrow \infty$ does not depend on any internal edge of the path, $\mathbf P_p(\gamma_i\longleftrightarrow \infty|\mathcal A_i)=\mathbf P_p(\gamma_i\longleftrightarrow \infty)$. By using this observation and using the lower bound \eqref{eq:lower_bound_path_not_connected} , 
    \[
    \mathbf P_p(\gamma_i \text{ first open path},\gamma_i \centernot\longleftrightarrow \infty)  \ge ce^{-C\eps t} \mathbf P_p (\gamma_i \text{ first open path}). 
    \]
    Since the event $\big\{d_\mathrm{chem} (0,\partial \Lambda_R)\le t,\mathrm{Arm_R},0\centernot\longleftrightarrow \infty\big\}$ is equal to the disjoint union of the events $\{\gamma_i \text{ first open path}, \gamma_i\centernot\longleftrightarrow \infty\}$ for $1\le i\le n$, we have
    \[
    \begin{aligned}
    \pi^{\mathrm{tr}}_p(R)&\ge \mathbf P_p(d_\mathrm{chem} \big(0,\partial \Lambda_R)\le t ,0\centernot\longleftrightarrow \infty\big) 
    \\
    &\ge  ce^{-C\eps t}\sum_{1\le i\le n} \mathbf P_p(\gamma_i \text{ first open path}) = ce^{-C\eps t} \mathbf P_p\big(d_\mathrm{chem} \big(0,\partial \Lambda_R)\le t\big)
    \\
    &\ge ce^{-C\eps t} \mathbf P_{p_c}\big(d_\mathrm{chem} \big(0,\partial \Lambda_R)\le t\big). 
    \end{aligned}
    \]
    This part of the proof is finished by setting $t= \min\{R\xi,R^2\}$ and using \eqref{eq:critical_chemical_distance_lower}.

    Now, let $p\le p_0$ and $p-p_c\ge p'$. The event that the straight path of $R$ edges between $0$ and $Re_1$ is open and all other adjacent edges are closed implies the one arm. Since this path has $R+1$ vertices and each vertex has at most $2d$ incident edges,
    \[
    \begin{aligned}
        \pi_p^{\mathrm{tr}}(R)\ge p^{R}(1-p)^{2d(R+1)}\ge p_c^R (1-p_0)^{2d(R+1)}\ge ce^{-CR}, 
    \end{aligned}
    \]
    where the constants appearing in the last inequality are uniform. The proof is finished by multiplying by $R^{-2}$ and using \eqref{eq:critical_one_arm}.
\end{proof}
\section*{Acknowledgements}
C.M.-A. has been supported by the Deutsche Forschungsgemeinschaft (DFG, German Research Foundation) – Projektnummer 552316285. 


\bibliographystyle{abbrv}
    \bibliography{ref}

\end{document}